\documentclass[11pt,reqno]{amsart}
\usepackage{graphicx}
\usepackage{verbatim}
\usepackage{textcomp}
\usepackage{amssymb}
\usepackage{cite}
\usepackage{amsmath}
\usepackage{latexsym}
\usepackage{amscd}
\usepackage{amsthm}
\usepackage{mathrsfs}
\usepackage{comment}
\usepackage{bm}
\usepackage{url}
\usepackage{hyperref}
\usepackage{bookmark}
\allowdisplaybreaks[3]
\newtheorem{thm}{Theorem}[section]
\newtheorem{corr}[thm]{Corollary}
\newtheorem{lem}[thm]{Lemma}

\theoremstyle{definition}

\theoremstyle{remark}
\newtheorem{rem}{Remark}[section]
\numberwithin{equation}{section}
\begin{document}
\title[Gradient estimates for \(u_t-\Delta_pu=a(t)u^\sigma\)]
{Gradient estimates for \(u_t-\Delta_pu=a(t)u^\sigma\) on complete Riemannian manifolds}

\author{Jingxu Liu}
\author{Guoxin Wei}

\address{School of Mathematical Sciences, South China Normal University, Guangzhou, 510631, P. R. China.}
\address{School of Mathematical Sciences, South China Normal University, Guangzhou, 510631, P. R. China.}

\email{jxl2024@126.com (J. Liu)}
\email{weiguoxin@tsinghua.org.cn (G. Wei)}

\begin{abstract}
In this paper, we study positive smooth solutions of the nonlinear parabolic equation
\[u_t-\Delta_p u=a(t)u^\sigma\]
on complete connected Riemannian manifolds with Ricci curvature bounded from below. By combining weighted integral estimates with the Bishop-Gromov volume comparison theorem, we establish global Li-Yau type gradient
estimates for $p>2$ under either of the following conditions: $a(t)\leq0$ and $\sigma>p-1$, or $a(t)\geq0$ and $\sigma\leq1$, where $a_t\geq-K|a|$ for some constant $K\geq0$.
Our approach requires only an upper bound on either $|\nabla u|^{p-2}$ or $u$, without imposing any positive lower bound on the gradient. As applications, we derive a Harnack inequality and a time monotonicity formula when the Ricci curvature is nonnegative and $a(t)$ is nondecreasing.
\end{abstract}



\maketitle

\section{Introduction}
Let $(M^n,g)$ be an $n$-dimensional $(n\geq3)$ complete connected Riemannian manifold with Ricci curvature satisfying
$$\operatorname{Ric}\geq-(n-1)\kappa g,$$
where $\kappa\geq0$ is a constant. We consider
\begin{equation}\label{1-Int-1}
\partial_{t}u-\Delta_{p}u=a(t)u^{\sigma}\qquad\text{on }M\times(0,T],
\end{equation}
where $\sigma\in\mathbb{R}$, $a(t)\in C^1((0,T])$ and
$$\Delta_{p} u:=\mathrm{div}(|\nabla u|^{p-2}\nabla u).$$

The study of gradient estimates in this setting goes back to the work of Li and Yau \cite{Li1986}, which remains a basic tool in nonlinear partial differential equations on Riemannian manifolds. Li \cite{Li1991} established gradient estimates and Harnack inequalities for a class of nonlinear parabolic and elliptic equations. For porous medium and fast diffusion equations, Lu, Ni, V\'{a}zquez and Villani \cite{Lu2009} derived local Aronson-B\'{e}nilan estimates and entropy formulae. Further developments were obtained by Huang, Huang and Li \cite{Huang2013} and Huang and Li \cite{Huang2014}. More recently, Huang and Shen \cite{Huang2025} introduced a Moser iteration approach to gradient estimates for these equations.

For equations involving the \(p\)-Laplace operator, Kotschwar and Ni \cite{K2009} established gradient estimates for \(p\)-harmonic functions and nonlinear diffusion equations. Zhao and Wang \cite{Zhao2017} obtained gradient estimates for the \(p\)-Laplacian Lichnerowicz equation with a nonnegative constant coefficient and a negative reaction exponent on compact manifolds.

For the nonlinear reaction-diffusion equation
\[u_t=\Delta_p(u^\gamma)+cu^\sigma,\]
Wang and Wang \cite{Wang2014} established Li-Yau type and Hamilton type gradient estimates on closed Riemannian manifolds with nonnegative Ricci curvature. When \(\gamma=1\) and \(p>2\), their Theorem 1.1 requires
\[c(\sigma-1)\left(\sigma-\frac1{p-1}\right)\geq0.\]
For \(c>0\), the range \(\frac{1}{p-1}<\sigma<1\) considered in this paper lies outside this condition, as does our range \(\sigma>p-1\) for \(c<0\). For the corresponding elliptic equations with power nonlinearities, we refer to He, Wang and Wei \cite{He2024} and Wang and Zhang \cite{Wang2026}.

Recently, Song and Wu \cite{Song2026} established gradient estimates for the semilinear parabolic equation
\[u_t-\Delta u=a(x,t)u^\sigma\]
by means of the Nash-Moser iteration technique. Shen, Wang and Wang \cite{Shen2026} further studied the porous medium equation
\[u_t-\Delta u^m=a(x,t)u^q,\qquad m>1,\]
and obtained local differential gradient estimates for positive weak solutions bounded above and away from zero. Both works treated fixed-sign and sign-changing source terms and derived corresponding Liouville-type theorems.

On the other hand, S\"{u}rig \cite{P.2025} investigated gradient estimates for Leibenson's equation
\[u_t=\Delta_p(u^\ell).\]
In the slow diffusion regime, both upper and positive lower bounds on \(V|\nabla V|^{p-2}\) were imposed, where \(V\) denotes the pressure function. Following Corollary 1.2 in [12], S\"{u}rig raised the question of whether the global positive lower bound could be removed. When \(\ell=1\) and \(p>2\), we have
\[V|\nabla V|^{p-2}=\frac{p-1}{p-2}|\nabla u|^{p-2}.\]
In the absence of a reaction term, our first result provides a global gradient estimate under the upper bound alone in this special case.

Motivated by the above works, we establish global Li-Yau type gradient estimates for \eqref{1-Int-1} for the full range \(p>2\), under the assumption \(a_t\geq-K|a|\), in the following two cases:
\[\begin{array}{ll}
\mathrm{(i)}&a(t)\leq0,\qquad \sigma>p-1,\\[1mm]
\mathrm{(ii)}&a(t)\geq0,\qquad \sigma\leq1.
\end{array}\]
The main difficulty arises from the degeneracy of the \(p\)-Laplace operator and the additional terms introduced by the reaction term. To overcome this difficulty, we construct a two-parameter auxiliary function and derive a weighted integral inequality. By combining this inequality with the Bishop-Gromov volume comparison theorem \cite{Lee2018}, we obtain global gradient estimates under either an upper bound on \(|\nabla u|^{p-2}\) or an upper bound on \(u\). In particular, the latter estimate requires neither an upper nor a positive lower bound on the gradient.

As applications, we derive a space-time Harnack inequality and a time monotonicity formula under nonnegative Ricci curvature and the assumption \(a_t\geq0\). We now state our main results.
\begin{thm}\label{thm-1}
Let \((M^n,g)\) be an \(n\)-dimensional complete connected Riemannian manifold with Ricci curvature satisfying
$\operatorname{Ric}\geq-(n-1)\kappa g$, for some constant \(\kappa\geq0\). Let \(u\) be a positive smooth solution of the equation \eqref{1-Int-1}
on \(M\times(0,T]\), where \(n\geq3\), \(p>2\), and \(a\in C^1((0,T])\). Assume that
\[0\leq|\nabla u|^{p-2}\leq\Lambda_{\max},\qquad a_t\geq-K|a|\]
for some constants \(\Lambda_{\max}>0\) and \(K\geq0\). Suppose that one of the following conditions holds:\\
(1) \(a(t)\leq0\) and \(\sigma>p-1\);\\
(2) \(a(t)\geq0\) and \(\sigma\leq1\).\\
Then, for any \(0<\lambda<\frac{1}{p-1}\) and any \(\delta\) in the corresponding range specified in Remark 1.1, we have
\begin{align}\label{0-Int-1}
\sup_M\left(\lambda(p-1)\frac{|\nabla u|^p}{u^2}+\delta a(t)u^{\sigma-1}
-\frac{u_t}{u}\right)\leq\frac1{(p-2)t}+C_5\kappa\Lambda_{\max}+C_6K
\end{align}
for all \(t\in(0,T]\), where $C_{5}$, $C_{6}$ depend only on \(n,p,\sigma,\lambda\) and \(\delta\).
\end{thm}

\begin{rem}\label{rem-1} In Theorem \ref{thm-1}, the constant \(\delta\) can be chosen explicitly as follows:\\
(1) If \(a(t)\leq0\) and \(\sigma>p-1\), then
\[-\frac{\sigma-p+1}{(p-2)(1+\sigma)}\leq\delta<0.\]
(2) If \(a(t)\geq0\) and \(\sigma\leq1\), then
\[0<\delta<\min\left\{\frac12,\,\frac{\lambda(p-1)}{1+\lambda(p-2)},\,\frac{p\lambda(p-1)}
{p\lambda(p-1)+n(p-2)}\right\}.\]
In particular, \(\delta a(t)\geq0\) in both cases.
\end{rem}

\begin{thm}\label{thm-2}
Let \((M^n,g)\) be an \(n\)-dimensional complete connected Riemannian manifold with Ricci curvature satisfying
$\operatorname{Ric}\geq-(n-1)\kappa g$, for some constant \(\kappa\geq0\). Let \(u\) be a positive smooth solution of the equation \eqref{1-Int-1} on \(M\times(0,T]\) satisfying
\[0<u\leq M_0\]
for some constant \(M_0>0\). Suppose that \(n\geq3\), \(p>2\), \(a\in C^1((0,T])\), and
\[a_t\geq-K|a|\]
for some constant \(K\geq0\). Assume that one of the following conditions holds:\\
(1) \(a(t)\leq0\) and \(\sigma>p-1\);\\
(2) \(a(t)\geq0\) and \(\sigma\leq1\).\\
Then, for any \(0<\lambda<\frac{1}{p-1}\) and any \(\delta\) in the corresponding range specified in Remark 1.1, we have
\begin{align}\label{0-Int-2}
\lambda(p-1)\frac{|\nabla u|^p}{u^2}
+\delta a(t)u^{\sigma-1}-\frac{u_t}{u}\leq\frac{1}{(p-2)t}+C_8\kappa^{\frac p2}M_0^{p-2}+C_9K
\end{align}
on \(M\times(0,T]\), where $C_8$, $C_9$ depend only on \(n,p,\sigma,\lambda\) and \(\delta\).
\end{thm}

\begin{rem}\label{rem-2} Compared with Theorem \ref{thm-1}, Theorem \ref{thm-2} requires neither an upper bound nor a positive lower bound on \(|\nabla u|^{p-2}\). Instead, only an upper bound on \(u\) is imposed. The key observation is the identity
\[|\nabla u|^{p-2}=u^{\frac{2(p-2)}p}\widetilde Y^{1-\frac2p},\]
which, together with the choice \(\varphi=(t-s)\psi^p\), allows the additional terms arising from the spatial cut-off function to be absorbed into the left-hand side of \eqref{1-Int-34}.
\end{rem}

\begin{corr}\label{corr-1}
Under the assumptions of either Theorem \ref{thm-1} or Theorem \ref{thm-2}, suppose in addition that
\[\operatorname{Ric}\geq0,\qquad a_t\geq0,\]
then, for any \(0<\lambda<\frac1{p-1}\) and any \(\delta\) satisfying the corresponding condition in Remark \ref{rem-1}, both Theorems \ref{thm-1} and \ref{thm-2} yield
\begin{align}\label{0-Int-3}
\sup_M\left(\lambda(p-1)\frac{|\nabla u|^p}{u^2}+\delta a(t)u^{\sigma-1}
-\frac{u_t}{u}\right)\leq\frac1{(p-2)t}
\end{align}
for all \(t\in(0,T]\).
\end{corr}

\begin{corr}\label{corr-2}
Under the assumptions of Corollary \ref{corr-1}, we have
\begin{align}\label{0-Int-4}
\frac{|\nabla u|^p}{u^2}+\beta|a(t)|u^{\sigma-1}-\frac{u_t}{u}
\leq\frac{1}{Qt}
\end{align}
on \(M\times(0,T]\), where the constants \(\beta\) and \(Q\) are given as follows:\\
(1) If \(a(t)\leq0\) and \(\sigma>p-1\), then
\[\beta=\frac{\sigma-p+1}{(p-2)(1+\sigma)},\]
and
\[Q=p-2+\frac{p(p-2)\sigma\beta}{p(1+\beta)+n(p-2)\sigma\beta}.\]
(2) If \(a(t)\geq0\) and \(\sigma\leq1\), then
\[
\beta=\frac{p}{p+n(p-2)\max\{\sigma,0\}},
\qquad
Q=p-2+\frac pn.
\]
In particular, if \(a\equiv0\), then \eqref{0-Int-4} holds independently of \(\sigma\), with \(\beta=0\) and \(Q=p-2+\frac pn\), that is,
\[
\frac{|\nabla u|^p}{u^2}-\frac{u_t}{u}
\leq\frac{n}{[p+n(p-2)]t}.
\]
\end{corr}

\begin{corr}\label{corr-3}(Harnack inequality). Under the assumptions of Corollary \ref{corr-2}, for any \(x_1,x_2\in M\) and \(0<t_1<t_2\leq T\), we have
\begin{align}\label{0-Int-5}
t_1^{\frac{p-2}{(p-1)Q}}u^{\frac{p-2}{p-1}}(x_1,t_1)\leq t_2^{\frac{p-2}{(p-1)Q}}
u^{\frac{p-2}{p-1}}(x_2,t_2)+\frac{p-2}{p^{\frac{p}{p-1}}}
\left[\frac{d^p(x_1,x_2)}{I_Q(t_1,t_2)}\right]^{\frac1{p-1}},
\end{align}
where
\[
I_Q(t_1,t_2)
=\int_{t_1}^{t_2}s^{-\frac{p-2}{Q}}\,ds
=\frac{Q}{Q-p+2}
\left(t_2^{\frac{Q-p+2}{Q}}
-t_1^{\frac{Q-p+2}{Q}}\right),
\]
\(d(x_1,x_2)\) denotes the geodesic distance between \(x_1\) and \(x_2\), and \(Q\) is given in Corollary \ref{corr-2}.
\end{corr}

\begin{corr}\label{corr-4}
Under the assumptions of Corollary \ref{corr-2}, for any \(x\in M\) and \(0<t_1<t_2\leq T\), we have
\begin{align}\label{0-Int-6}
u(x,t_1)\leq
\left(\frac{t_2}{t_1}\right)^{\frac1{Q}}u(x,t_2).
\end{align}
More precisely,
\begin{align}\label{0-Int-7}
t_2^{\frac1Q}u(x,t_2)-t_1^{\frac1Q}u(x,t_1)
\geq\int_{t_1}^{t_2}t^{\frac1Q}
\left(\frac{|\nabla u|^p}{u}+\beta|a(t)|u^\sigma
\right)(x,t)\,dt,
\end{align}
where \(\beta\) is given in Corollary \ref{corr-2}.
\end{corr}

\section{Proof of Theorem 1.1}
Let $v=-\ln u$, \eqref{1-Int-1} becomes
\begin{equation}\label{1-Int-2}
\Delta_{p}v=(p-1)|\nabla v|^{p}+a(t)e^{(p-1-\sigma)v}+e^{(p-2)v}v_{t}.
\end{equation}
Now we set
$$G:=\lambda(p-1)|\nabla v|^{p}+\delta a(t)e^{(p-1-\sigma)v}+e^{(p-2)v}v_{t},$$
where $\lambda\in(0,1)$ and $\delta$ are constants to be determined later.
Define the linearized operator \(\mathcal L\) by
$$\mathcal{L}:=\text{div}(|\nabla v|^{p-2}A(\nabla\cdot)),$$
where $A=Id+(p-2)\frac{\nabla v\bigotimes\nabla v}{|\nabla v|^2}$, then we have
\begin{align}\label{1-Int-3}
(\mathcal L-e^{(p-2)v}\partial_t)G=&\lambda(p-1)(\mathcal L-e^{(p-2)v}\partial_t)|\nabla v|^p\notag\\
&+\delta(\mathcal L-e^{(p-2)v}\partial_t)(a(t)e^{(p-1-\sigma)v})\notag\\
&+(\mathcal L-e^{(p-2)v}\partial_t)(e^{(p-2)v}v_t).
\end{align}
To estimate the first term on the right-hand side of \eqref{1-Int-3}, we recall the \(p\)-Bochner formula (see Wang and Li \cite{WangLi2016}, Lemma 2.1] with \(f\equiv 0\)). On the set where \(|\nabla v|>0\), we have
\begin{align}\label{1-Int-4}
\frac{1}{p}\mathcal L(|\nabla v|^p)
=&|\nabla v|^{2p-4}\left(|\operatorname{Hess}v|_A^2
+\operatorname{Ric}(\nabla v,\nabla v)\right)+|\nabla v|^{p-2}
\langle\nabla v,\nabla\Delta_pv\rangle.
\end{align}
Combining \eqref{1-Int-2} and \eqref{1-Int-4}, we obtain
\begin{align}\label{1-Int-5}
&\bigl(\mathcal L-e^{(p-2)v}\partial_t\bigr)|\nabla v|^p\notag\\
=&p|\nabla v|^{2p-4}
\left(|\operatorname{Hess}v|_A^2+\operatorname{Ric}(\nabla v,\nabla v)\right)
+p(p-2)e^{(p-2)v}v_t|\nabla v|^p\notag\\
&+p(p-1-\sigma)a(t)e^{(p-1-\sigma)v}|\nabla v|^p+p(p-1)|\nabla v|^{p-2}\bigl\langle\nabla v,\nabla(|\nabla v|^p)\bigr\rangle,
\end{align}
where
$$|\operatorname{Hess}v|_A^2:=\sum_{i,j,k,\ell=1}^{n} A^{ik}A^{j\ell}v_{ij}v_{k\ell},\qquad v_{ij}=(\operatorname{Hess}v)_{ij}.$$
For the second term on the right-hand side of \eqref{1-Int-3}, by $\mathcal Lv=(p-1)\Delta_pv$, we have
\begin{align}\label{1-Int-6}
\mathcal L(e^{(p-1-\sigma)v})=&(p-1-\sigma)(p-1)
e^{(p-1-\sigma)v}\Delta_pv\notag\\
&+(p-1-\sigma)^2(p-1)e^{(p-1-\sigma)v}|\nabla v|^p,
\end{align}
so
\begin{align}\label{1-Int-7}
&(\mathcal L-e^{(p-2)v}\partial_t)(ae^{(p-1-\sigma)v})\notag\\
=&-e^{(2p-3-\sigma)v}a_t+(p-1-\sigma)(p-1)ae^{(p-1-\sigma)v}\Delta_pv\notag\\
&+(p-1-\sigma)^2(p-1)ae^{(p-1-\sigma)v}|\nabla v|^p-(p-1-\sigma)ae^{(2p-3-\sigma)v}v_t.
\end{align}
Combining this with \eqref{1-Int-2}, we have
\begin{align}\label{1-Int-8}
&(\mathcal L-e^{(p-2)v}\partial_t)(ae^{(p-1-\sigma)v})\notag\\
=&-e^{(2p-3-\sigma)v}a_t+(p-1-\sigma)(p-1)(2p-2-\sigma)ae^{(p-1-\sigma)v}|\nabla v|^p\notag\\
&+(p-1-\sigma)(p-1)a^2e^{2(p-1-\sigma)v}+(p-1-\sigma)(p-2)ae^{(2p-3-\sigma)v}v_t.
\end{align}
For the third term on the right-hand side of \eqref{1-Int-3}, by
\begin{align}
\partial_t(\Delta_pv)=&\operatorname{div}\left[\partial_t(|\nabla v|^{p-2}\nabla v)\right]\notag\\
=&\operatorname{div}\Big[|\nabla v|^{p-2}\nabla v_t+(p-2)|\nabla v|^{p-4}\langle\nabla v,\nabla v_t\rangle\nabla v\Big]\notag\\
=&\operatorname{div}\left(|\nabla v|^{p-2}A(\nabla v_t)\right)\notag\\
=&\mathcal L(v_t)\notag
\end{align}
we have
\begin{align}\label{1-Int-9}
\mathcal L(v_t)=&p(p-1)|\nabla v|^{p-2}
\langle\nabla v,\nabla v_t\rangle+e^{(p-1-\sigma)v}a_t+(p-1-\sigma)ae^{(p-1-\sigma)v}v_t\notag\\
&+e^{(p-2)v}v_{tt}+(p-2)e^{(p-2)v}v_t^2.
\end{align}
and
\begin{align}\label{1-Int-10}
\mathcal L(e^{(p-2)v})=&(p-2)(p-1)e^{(p-2)v}\Delta_pv+(p-2)^2(p-1)e^{(p-2)v}|\nabla v|^p.
\end{align}
So
\begin{align}\label{1-Int-11}
&(\mathcal L-e^{(p-2)v}\partial_t)(e^{(p-2)v}v_t)\notag\\
=&(p-1)(3p-4)e^{(p-2)v}|\nabla v|^{p-2}
\langle\nabla v,\nabla v_t\rangle+(p-1-\sigma)ae^{(2p-3-\sigma)v}v_t\notag\\
&+e^{(2p-3-\sigma)v}a_t+(p-2)(p-1)e^{(p-2)v}v_t\Delta_pv+(p-2)^2(p-1)e^{(p-2)v}v_t|\nabla v|^p.
\end{align}
Using
$$e^{(p-2)v}\nabla v_t=\nabla(e^{(p-2)v}v_t)-(p-2)e^{(p-2)v}v_t\nabla v$$
and substituting \eqref{1-Int-2} for $\Delta_pv$ in \eqref{1-Int-11}, we obtain
\begin{align}\label{1-Int-12}
&(\mathcal L-e^{(p-2)v}\partial_t)
(e^{(p-2)v}v_t)\notag\\
=&(p-1)(3p-4)|\nabla v|^{p-2}\langle\nabla v,\nabla(e^{(p-2)v}v_t)\rangle-(p-2)(p-1)^2e^{(p-2)v}v_t|\nabla v|^p\notag\\
&+\big[(p-1)^2-\sigma\big]ae^{(2p-3-\sigma)v}v_t+(p-2)(p-1)e^{2(p-2)v}v_t^2+e^{(2p-3-\sigma)v}a_t.
\end{align}
By the definition of $G$, we have
\begin{align}\label{1-Int-13}
\nabla(e^{(p-2)v}v_t)=&\nabla G-\lambda(p-1)\nabla|\nabla v|^p-\delta(p-1-\sigma)ae^{(p-1-\sigma)v}\nabla v.
\end{align}
According to \eqref{1-Int-5}, \eqref{1-Int-8}, \eqref{1-Int-12}, \eqref{1-Int-13}, and $\text{Ric}\geq-(n-1)\kappa g$, we have
\begin{align}\label{1-Int-14}
(\mathcal L-e^{(p-2)v}\partial_t)G\geq&p\lambda(p-1)|\nabla v|^{2p-4}|\mathrm{Hess}\ v|_{A}^{2}-(n-1)(p-1)p\lambda \kappa|\nabla v|^{2p-2}\notag\\
&+(p-1)(3p-4)|\nabla v|^{p-2}\langle\nabla v,\nabla G\rangle\notag\\
&-2\lambda(p-2)(p-1)^2|\nabla v|^{p-2}\langle\nabla v,\nabla|\nabla v|^p\rangle\notag\\
&+(p-1)(p-1-\sigma)\big[p\lambda-\delta(p-2+\sigma)\big]
ae^{(p-1-\sigma)v}|\nabla v|^p\notag\\
&+(p-2)(p-1)\big[p\lambda-(p-1)\big]e^{(p-2)v}v_t|\nabla v|^p\notag\\
&+\big[(p-1)^2-\sigma+\delta(p-2)(p-1-\sigma)\big]ae^{(2p-3-\sigma)v}v_t\notag\\
&+(p-2)(p-1)e^{2(p-2)v}v_t^2+(1-\delta)e^{(2p-3-\sigma)v}a_t\notag\\
&+\delta(p-1-\sigma)(p-1)a^2e^{2(p-1-\sigma)v}.
\end{align}
Because of
$$e^{(p-2)v}v_t=G-\lambda(p-1)|\nabla v|^p-\delta ae^{(p-1-\sigma)v},$$
we have
\begin{align}\label{1-Int-15}
&(\mathcal L-e^{(p-2)v}\partial_t)G\notag\\
\geq&p\lambda(p-1)|\nabla v|^{2p-4}|\operatorname{Hess}v|_A^2-p\lambda(p-1)(n-1)\kappa|\nabla v|^{2p-2}\notag\\
&-(p-2)\sigma\delta(1-\delta)a^2e^{2(p-1-\sigma)v}+(1-\delta)e^{(2p-3-\sigma)v}a_t+(p-2)(p-1)G^2\notag\\
&+(p-1)(1-\sigma)\big[\lambda(p-1)-\delta\big(\sigma+\lambda(p-2)\big)\big]ae^{(p-1-\sigma)v}|\nabla v|^p\notag\\
&+\big[(p-1)^2-\sigma-\delta(p-2)(p-1+\sigma)\big]ae^{(p-1-\sigma)v}G\notag\\
&+(p-1)(3p-4)|\nabla v|^{p-2}\langle\nabla v,\nabla G\rangle\notag\\
&-2\lambda(p-2)(p-1)^2|\nabla v|^{p-2}\langle\nabla v,\nabla|\nabla v|^p\rangle\notag\\
&-(p-2)(p-1)\big[p-1+\lambda(p-2)\big]G|\nabla v|^p\notag\\
&+\lambda(p-2)(p-1)^2(p-1-\lambda)|\nabla v|^{2p}.
\end{align}
For the term $|\nabla v|^{p-2}\langle\nabla v,\nabla|\nabla v|^p\rangle$, according to
$$
|\nabla v|^{p-2}\langle\nabla v,\nabla|\nabla v|^p\rangle=p|\nabla v|^{2p-4}
\operatorname{Hess}v(\nabla v,\nabla v),
$$
and using
$$A\nabla v=(p-1)\nabla v,$$
we obtain
\begin{align}\label{1-Int-16}
\Big|\operatorname{Hess}v-\frac{p-2}{p-1}dv\otimes dv\Big|_A^2=
&|\operatorname{Hess}v|_A^2-2(p-2)(p-1)\operatorname{Hess}v(\nabla v,\nabla v)+(p-2)^2|\nabla v|^4.
\end{align}
So
\begin{align}\label{1-Int-17}
&p\lambda(p-1)|\nabla v|^{2p-4}|\operatorname{Hess}v|_A^2
-2\lambda(p-2)(p-1)^2|\nabla v|^{p-2}
\langle\nabla v,\nabla|\nabla v|^p\rangle\notag\\
=&p\lambda(p-1)|\nabla v|^{2p-4}
\Big|\operatorname{Hess}v-\frac{p-2}{p-1}dv\otimes dv\Big|_A^2
-p\lambda(p-1)(p-2)^2|\nabla v|^{2p}\notag\\
\geq&\frac{p\lambda(p-1)}{n}
[\Delta_pv-(p-2)|\nabla v|^p]^2-p\lambda(p-1)(p-2)^2|\nabla v|^{2p}.
\end{align}
Combining with
$$
\Delta_pv-(p-2)|\nabla v|^p=G+\big[1-\lambda(p-1)\big]|\nabla v|^p+(1-\delta)ae^{(p-1-\sigma)v},
$$
\eqref{1-Int-15} becomes
\begin{align}\label{1-Int-18}
&(\mathcal L-e^{(p-2)v}\partial_t)G\notag\\
\ge&\frac{p\lambda(p-1)}{n}\Big[G+\big(1-\lambda(p-1)\big)|\nabla v|^p+(1-\delta)ae^{(p-1-\sigma)v}\Big]^2
+(p-2)(p-1)G^2\notag\\
&-p\lambda(p-1)(n-1)\kappa|\nabla v|^{2p-2}-(p-2)(p-1)\big[p-1+\lambda(p-2)\big]G|\nabla v|^p\notag\\
&+\lambda(p-2)(p-1)\big[1-\lambda(p-1)\big]|\nabla v|^{2p}-(p-2)\sigma\delta(1-\delta)a^2e^{2(p-1-\sigma)v}\notag\\
&+(p-1)(1-\sigma)\big[\lambda(p-1)-\delta\big(\sigma+\lambda(p-2)\big)\big]ae^{(p-1-\sigma)v}|\nabla v|^p\notag\\
&+\big[(p-1)^2-\sigma-\delta(p-2)(p-1+\sigma)\big]ae^{(p-1-\sigma)v}G+(1-\delta)e^{(2p-3-\sigma)v}a_t\notag\\
&+(p-1)(3p-4)|\nabla v|^{p-2}\langle\nabla v,\nabla G\rangle.
\end{align}

Now we let
$$\widetilde G=e^{-(p-2)v}G=u^{p-2}G,$$
so
$$\widetilde G=\lambda(p-1)\frac{|\nabla u|^p}{u^2}+\delta a(t)u^{\sigma-1}-\frac{u_t}{u}.$$
By the product rule, we have
\begin{align}\label{1-Int-19}
(\mathcal L-e^{(p-2)v}\partial_t)\widetilde G
=&e^{-(p-2)v}(\mathcal L-e^{(p-2)v}\partial_t)G+G(\mathcal L-e^{(p-2)v}\partial_t)e^{-(p-2)v}\notag\\
&+2|\nabla v|^{p-2}\langle A\nabla e^{-(p-2)v},\nabla G\rangle.
\end{align}
Combining with the definition of $G$, we have
$$e^{(p-2)v}v_t=G-\lambda(p-1)|\nabla v|^p-\delta a(t)e^{(p-1-\sigma)v},$$
and
$$\Delta_pv=G+[p-1-\lambda(p-1)]|\nabla v|^p+(1-\delta)a(t)e^{(p-1-\sigma)v}.$$
So we have
\begin{align}\label{1-Int-20}
&(\mathcal L-e^{(p-2)v}\partial_t)e^{-(p-2)v}\notag\\
=&\mathcal L (e^{-(p-2)v})-e^{(p-2)v}\partial_t(e^{-(p-2)v})\notag\\
=&-(p-2)e^{-(p-2)v}\mathcal L v+(p-2)^2(p-1)e^{-(p-2)v}|\nabla v|^p+(p-2)v_{t}\notag\\
=&e^{-(p-2)v}[-(p-2)(p-1)\Delta_pv+(p-2)^2(p-1)|\nabla v|^p+(p-2)e^{(p-2)v}v_t]\notag\\
=&e^{-(p-2)v}\Big\{-(p-2)^2G-(p-2)[(p-1)(1-\lambda(p-1))+\lambda(p-1)]|\nabla v|^p\notag\\
&-(p-2)(p-1-(p-2)\delta)a(t)e^{(p-1-\sigma)v}\Big\}.
\end{align}
Substituting \eqref{1-Int-18} and \eqref{1-Int-20} into \eqref{1-Int-19}, and noting that
\[2|\nabla v|^{p-2}\langle A\nabla e^{-(p-2)v},\nabla G\rangle
=-2(p-2)(p-1)e^{-(p-2)v}|\nabla v|^{p-2}\langle\nabla v,\nabla G\rangle\]
and
\[e^{-(p-2)v}\nabla G=\nabla\widetilde G+(p-2)e^{-(p-2)v}G\nabla v,\]
we obtain
\begin{align}\label{1-Int-21}
&(\mathcal L-e^{(p-2)v}\partial_t)\widetilde G\notag\\
\geq&e^{-(p-2)v}\Big\{\frac{p\lambda(p-1)}n\Big[G+(1-\lambda(p-1))|\nabla v|^p
+(1-\delta)ae^{(p-1-\sigma)v}\Big]^2\notag\\
&+(p-2)G^2+\lambda(p-1)(p-2)(1-\lambda(p-1))|\nabla v|^{2p}-(p-2)\sigma\delta(1-\delta)
a^2e^{2(p-1-\sigma)v}\notag\\
&+(1-\sigma)\big[\lambda(p-1)^2-\delta((p-1)\sigma+\lambda(p-1)(p-2))\big]
|\nabla v|^pae^{(p-1-\sigma)v}\notag\\
&+[p-1-\sigma-\delta(p-2)(1+\sigma)]a(t)e^{(p-1-\sigma)v}G
\Big\}\notag\\
&-p\lambda(p-1)(n-1)\kappa e^{-(p-2)v}|\nabla v|^{2p-2}\notag\\
&+p(p-1)|\nabla v|^{p-2}\langle\nabla v,\nabla\widetilde G\rangle
+(1-\delta)e^{(p-1-\sigma)v}a_t.
\end{align}
To proceed, we define the quadratic form
\begin{align}\label{1-Int-22}
H(X,Y,Z)=&\frac{p\lambda(p-1)}{n}
[X+(1-\lambda(p-1))Y+(1-\delta)Z]^2+(p-2)X^2\notag\\
&+\lambda(p-2)(p-1)[1-\lambda(p-1)]Y^2-(p-2)\sigma\delta(1-\delta)Z^2\notag\\
&+(1-\sigma)\big[\lambda(p-1)^2-\delta((p-1)\sigma+\lambda(p-1)(p-2))\big]YZ\notag\\
&+[p-1-\sigma-\delta(p-2)(1+\sigma)]XZ.
\end{align}
Then we have the following lemma.
\begin{lem}\label{lem1-Int-1}
Let \(n\geq3\), \(p>2\), \(0<\lambda<\frac{1}{p-1}\), and \(b=\lambda(p-1)\). For \(X>0\), \(Y\geq0\), and \(Z\in\mathbb R\). Suppose that one of the following conditions holds:\\
(1) \(Z\leq0,\ \sigma>p-1\), and
\[
-\frac{\sigma-p+1}{(p-2)(1+\sigma)}
\leq\delta<0.
\]
(2) \(Z\geq0,\ \sigma\leq1\), and
\[0<\delta<\min\left\{\frac{1}{2},\frac{(p-1)b}{p-1+b(p-2)},\frac{pb}{pb+n(p-2)}\right\}.\]
Then there exist positive constants \(C_1,C_2\), depending only on \(n,p,\sigma,\lambda\) and \(\delta\), such that
\begin{align}\label{1-Int-23}
H(X,Y,Z)\geq(p-2)X^2+C_1Y^2+C_2Z^2,
\end{align}
where
\[
C_2=
\begin{cases}
C_{2}^{*}=-(p-2)\sigma\delta(1-\delta)>0,
&\text{in case (1)},\\[4mm]
C_{2}^{**}=(1-\delta)\left[\frac{pb}{n}(1-\delta)-(p-2)\delta\right]>0,
&\text{in case (2)}.
\end{cases}
\]
\end{lem}
\proof
Since \(0<b<1\) and \(p>2\), we have
\[C_1:=(p-2)b(1-b)>0.\]
(1) For \(Z\leq0\) and \(\sigma>p-1\), taking
\[-\frac{\sigma-p+1}{(p-2)(1+\sigma)}\leq\delta<0,\]
we have
\[p-1-\sigma-\delta(p-2)(1+\sigma)\leq0\]
and
\[(1-\sigma)\big[(p-1)b-\delta((p-1)\sigma+b(p-2))\big]<0.\]
Since \(XZ,YZ\leq0\), by \eqref{1-Int-22}, we obtain
\begin{align}\label{1-Int-24}
H(X,Y,Z)\geq&\frac{pb}{n}
[X+(1-b)Y+(1-\delta)Z]^2+(p-2)X^2+(p-2)b(1-b)Y^2\notag\\
&-(p-2)\sigma\delta(1-\delta)Z^2\notag\\
\geq&(p-2)X^2+C_1Y^2+C_2Z^2,
\end{align}
where
\[C_2^{*}:=-(p-2)\sigma\delta(1-\delta)>0.\]
(2) For \(Z\geq0\) and \(\sigma\leq1\), taking
\[0<\delta<\min\left\{\frac{1}{2},\frac{(p-1)b}{p-1+b(p-2)},\frac{pb}{pb+n(p-2)}\right\},\]
we have
$$p-1-\sigma-\delta(p-2)(1+\sigma)=(1-\sigma)[1+\delta(p-2)]+(p-2)(1-2\delta)>0$$
and
\[(p-1)b-\delta[(p-1)\sigma+b(p-2)]\geq(p-1)b-\delta[p-1+b(p-2)]>0.\]
Since \(X,Y,Z\geq0\) and \(0<b,\delta<1\), we have
\[[X+(1-b)Y+(1-\delta)Z]^2\geq(1-\delta)^2Z^2.\]
Since \(\sigma\leq1\) and \(0<\delta<1\), it follows from \eqref{1-Int-22} that
\begin{align}\label{1-Int-25}
H(X,Y,Z)
\geq&(p-2)X^2+(p-2)b(1-b)Y^2+\frac{pb}{n}(1-\delta)^2Z^2
-(p-2)\sigma\delta(1-\delta)Z^2\notag\\
\geq&(p-2)X^2+(p-2)b(1-b)Y^2+(1-\delta)\left[\frac{pb}{n}(1-\delta)-(p-2)\delta\right]Z^2\notag\\
=&(p-2)X^2+C_1Y^2+C_2Z^2,
\end{align}
where
\[C_2^{**}:=(1-\delta)\left[\frac{pb}{n}(1-\delta)-(p-2)\delta\right]>0,\]
and the positivity of \(C_2\) follows from
\[\delta<\frac{pb}{pb+n(p-2)}.\]
\endproof

Now we set
\[Y=|\nabla v|^p,\qquad Z=a(t)e^{(p-1-\sigma)v},\]
\[\widetilde G=u^{p-2}G=\lambda(p-1)\frac{|\nabla u|^p}{u^2}+\delta a(t)u^{\sigma-1}-\frac{u_{t}}{u},\]
and
\[\widetilde Y=u^{p-2}Y=\frac{|\nabla u|^p}{u^2},\qquad\widetilde Z=u^{p-2}Z=a(t)u^{\sigma-1}.\]
Since \(v=-\ln u\), we have
\[u^{p-2}|\nabla v|^{p-2}=|\nabla u|^{p-2}\]
and
\[\nabla u^{p-2}=-(p-2)u^{p-2}\nabla v.\]
For
\[\rho=|\nabla u|^{p-2},\qquad B=\rho A,\]
where \(A\) is defined on \(\{|\nabla u|>0\}\) as above. On the critical set \(\{\nabla u=0\}\), we set \(A=I\) and \(B=0\). Define
\[
\mathcal L_uh=\operatorname{div}(B\nabla h).
\]
Using \(A\nabla v=(p-1)\nabla v\), we obtain
\begin{align}\label{1-Int-27}
\mathcal L_u\widetilde G
=&\operatorname{div}\left(u^{p-2}|\nabla v|^{p-2}A\nabla\widetilde G\right)\notag\\
=&u^{p-2}\mathcal L\widetilde G+|\nabla v|^{p-2}\langle\nabla u^{p-2},A\nabla\widetilde G\rangle\notag\\
=&u^{p-2}\mathcal L\widetilde G-(p-2)(p-1)|\nabla u|^{p-2}
\langle\nabla v,\nabla\widetilde G\rangle.
\end{align}
By the homogeneity of \(H\), we have
\[u^{2(p-2)}H(G,Y,Z)=H(\widetilde G,\widetilde Y,\widetilde Z).\]
Multiplying \eqref{1-Int-21} by \(u^{p-2}\) and using \eqref{1-Int-27}, together with the homogeneity of \(H\), we obtain
\begin{align}\label{1-Int-28}
(\mathcal L_u-\partial_t)\widetilde G
\geq&H(\widetilde G,\widetilde Y,\widetilde Z)-pb(n-1)\kappa\rho\widetilde Y\notag\\
&+2(p-1)\rho\langle\nabla v,\nabla\widetilde G\rangle+(1-\delta)a_tu^{\sigma-1}.
\end{align}

The above computations are initially carried out on \(\{|\nabla u|>0\}\). Since \(p>2\), the tensor \(|\nabla u|^{p-2}A\) extends continuously by zero to the critical set \(\Omega:=\{\nabla u=0\}\). Moreover, the map \(\xi\mapsto|\xi|^{p-2}\xi\) is of class \(C^1\), and hence
\[\mathcal L_u(u_t)=\partial_t(\Delta_pu)=u_{tt}-a_tu^\sigma-\sigma au^{\sigma-1}u_t\]
in the distributional sense.
Moreover, \(|\nabla u|^{p-2}A\nabla u=(p-1)|\nabla u|^{p-2}\nabla u\) is of class \(C^1\). We observe that the flux \(|\nabla u|^{p-2}A\nabla |\nabla u|^p\) is homogeneous of degree \(2p-3>1\) in \(\nabla u\), with \(\nabla^2u\) fixed. Its derivative with respect to \(\nabla u\) is locally \(O(|\nabla u|^{2p-4})\). Thus, the flux extends by zero as a \(C^1\) vector field. By the product rule, both sides of \eqref{1-Int-28} admit continuous representatives. Therefore, \eqref{1-Int-28} extends to \(\partial\Omega\) by continuity.

In the interior of \(\Omega\), we have \(u_t=au^\sigma\), \(\widetilde Y=0\) and \(\widetilde G=-(1-\delta)\widetilde Z\). A direct calculation gives
\begin{align}
(\mathcal L_u-\partial_t)\widetilde G
=&(1-\delta)(\sigma-1)\widetilde Z^2+(1-\delta)a_tu^{\sigma-1}\notag\\
=&H(\widetilde G,\widetilde Y,\widetilde Z)+(1-\delta)a_tu^{\sigma-1}\notag.
\end{align}
Consequently, \eqref{1-Int-28} holds in the distributional sense on \(M\times(0,T)\).

We first derive an evolution inequality for \(\widetilde G\) which will be used in the proofs of both Theorems \ref{thm-1} and \ref{thm-2}.
Then, in the distributional sense on \(M\times(0,T)\), we have
\begin{align}
(\mathcal L_u-\partial_t)\widetilde G\geq&H(\widetilde G,\widetilde Y,\widetilde Z)
-pb(n-1)\kappa\rho\widetilde Y\notag\\
&+2(p-1)\rho\langle\nabla v,\nabla\widetilde G\rangle+(1-\delta)a_tu^{\sigma-1}\notag.
\end{align}

\begin{lem}\label{lem1-Int-2}
Let \((M^n,g)\) be a complete Riemannian manifold satisfying \(\operatorname{Ric}\geq-(n-1)\kappa g\) for some constant \(\kappa\geq0\). Let \(u\) be a positive smooth solution of \eqref{1-Int-1} on \(M\times(0,T]\). Suppose that \(n\geq3\), \(p>2\), \(a(t)\in C^1((0,T])\), and
\[|\nabla u|^{p-2}\leq\Lambda_{\max},\qquad a_t\geq-K|a|,\]
for some constants \(\Lambda_{\max}>0\) and \(K\geq0\). Assume that either
$a(t)\leq0$, $\sigma>p-1$, or $a(t)\geq0$, $\sigma\leq1$ for all \(t\in(0,T]\). Let \(\lambda\) and \(\delta\) satisfy the corresponding conditions in Lemma \ref{lem1-Int-1}. We introduce the operator $\mathcal L_u$ defined by
\[\mathcal L_u:=\operatorname{div}\left(|\nabla u|^{p-2}A(\nabla\cdot)\right).\]
Then there exist positive constants \(C_3,C_4\), depending only on \(n,p,\sigma,\lambda\) and \(\delta\), such that the function
\[f:=\left(\widetilde G-\sqrt{\frac{C_3\kappa^2\Lambda_{\max}^2+C_4K^2}{p-2}}\right)_+\]
satisfies
\begin{align}\label{1-Int-26}
(\mathcal L_u-\partial_t)f
\geq&(p-2)f^2+\frac{C_1}{2}\widetilde Y^2+2(p-1)|\nabla u|^{p-2}\langle\nabla v,\nabla f\rangle
\end{align}
in the weak sense on \(\{f>0\}\), where \(C_1\) is given in Lemma \ref{lem1-Int-1}.
\end{lem}
\proof
By Lemma \ref{lem1-Int-1}, on \(\{\widetilde G>0\}\), we have
\[H(\widetilde G,\widetilde Y,\widetilde Z)
\geq(p-2)\widetilde G^2+C_1\widetilde Y^2+C_2\widetilde Z^2,
\]
where
\[
C_2=
\begin{cases}
C_{2}^{*}=-(p-2)\sigma\delta(1-\delta)>0,
&\text{in case (1)},\\[4mm]
C_{2}^{**}=(1-\delta)\left[\frac{pb}{n}(1-\delta)-(p-2)\delta\right]>0,
&\text{in case (2)}.
\end{cases}
\]
Since \(|\nabla u|^{p-2}\leq\Lambda_{\max}\), by Young's inequality,
\begin{align}\label{1-Int-29}
pb(n-1)\kappa|\nabla u|^{p-2}\widetilde Y\leq&
pb(n-1)\kappa\Lambda_{\max}\widetilde Y\notag\\
\leq&\frac{C_1}{2}\widetilde Y^2+\frac{p^2b^2(n-1)^2}{2C_1}\kappa^2\Lambda_{\max}^2\notag\\
=&\frac{C_1}{2}\widetilde Y^2+C_3\kappa^2\Lambda_{\max}^2,
\end{align}
where
\[C_3=\frac{p^2b^2(n-1)^2}{2C_1}>0.\]
Since \(\delta<1\) and \(a_t\geq-K|a|\), we have
\begin{align}\label{1-Int-30}
(1-\delta)a_tu^{\sigma-1}\geq-(1-\delta)K|a|u^{\sigma-1}=&-(1-\delta)K|\widetilde Z|\notag\\
\geq&-C_2\widetilde Z^2-\frac{(1-\delta)^2}{4C_2}K^2\notag\\
=&-C_2\widetilde Z^2-C_4K^2,
\end{align}
where
\[C_4=\frac{(1-\delta)^2}{4C_2}>0.\]
It follows from \eqref{1-Int-28}, \eqref{1-Int-29}, \eqref{1-Int-30} and Lemma \ref{lem1-Int-1} that, on \(\{\widetilde G>0\}\),
\begin{align}\label{1-Int-31}
(\mathcal L_u-\partial_t)\widetilde G
\geq&(p-2)\widetilde G^2+\frac{C_1}{2}\widetilde Y^2-C_3\kappa^2\Lambda_{\max}^2-C_4K^2\notag\\
&+2(p-1)|\nabla u|^{p-2}\langle\nabla v,\nabla\widetilde G\rangle.
\end{align}
On \(\{f>0\}\), by the definition of $f$,
\[\widetilde G=f+\sqrt{\frac{C_3\kappa^2\Lambda_{\max}^2+C_4K^2}{p-2}},\]
which implies
\begin{align}\label{1-Int-32}
&(p-2)\widetilde G^2
-C_3\kappa^2\Lambda_{\max}^2-C_4K^2\notag\\
=&(p-2)f^2+2\sqrt{(p-2)(C_3\kappa^2\Lambda_{\max}^2+C_4K^2)}\,f\notag\\
\geq&(p-2)f^2.
\end{align}
Set
\[D=\sqrt{\frac{C_3\kappa^2\Lambda_{\max}^2+C_4K^2}{p-2}}.\]
Since $f=(\widetilde G-D)_+$, we have $\widetilde G=f+D$ on $\{f>0\}$. Since \(D\) is constant, we have
\[\nabla\widetilde G=\nabla f,\qquad
(\mathcal L_u-\partial_t)\widetilde G
=(\mathcal L_u-\partial_t)f.\]
Since \(\widetilde G-f\) is constant on \(\{f>0\}\), substituting \eqref{1-Int-32} into \eqref{1-Int-31} yields
\begin{align}\label{1-Int-33}
(\mathcal L_u-\partial_t)f\geq&(p-2)f^2+\frac{C_1}{2}\widetilde Y^2
+2(p-1)|\nabla u|^{p-2}\langle\nabla v,\nabla f\rangle.
\end{align}
\endproof

\begin{lem}\label{lem1-Int-3}
Let \(p>2\), \(\rho=|\nabla u|^{p-2}\), and \(\widetilde Y=\frac{|\nabla u|^p}{u^2}\). Suppose that \(f\) is a nonnegative locally Lipschitz function on \(M\times(0,T]\) satisfying \eqref{1-Int-26}
in the weak sense on \(\{f>0\}\), where \(v=-\ln u\) and \(C_1>0\) is a constant. Let \(0<s<T\) and let \(\varphi\in C^1(M\times[s,T])\) be a nonnegative function with compact spatial support satisfying \(\varphi(\cdot,s)=0\). Then there exists a positive constant \(C=C(p)\) such that, for every \(m>2\),
\begin{align}\label{1-Int-34}
&\left(p-2-\frac{C}{m}\right)
\int_s^T\int_M f^{m+1}\varphi^{m+1}\,d\mu\,dt+\left(\frac{C_1}{2}-\frac{C}{m}\right)
\int_s^T\int_M\widetilde Y^2f^{m-1}\varphi^{m+1}\,d\mu\,dt\notag\\
\leq& Cm\int_s^T\int_M
\rho f^m\varphi^{m-1}|\nabla\varphi|^2\,d\mu\,dt+\frac{m+1}{m}
\int_s^T\int_Mf^m\varphi^m|\partial_t\varphi|\,d\mu\,dt,
\end{align}
where \(d\mu\) denotes the volume measure on \(M\).
\end{lem}
\proof
Taking \(f^{m-1}\varphi^{m+1}\) as a test function in \eqref{1-Int-26} and integrating over \(M\times(s,T)\), we obtain
\begin{align}\label{1-Int-35}
&(p-2)\int_s^T\int_M
f^{m+1}\varphi^{m+1}\,d\mu\,dt+\frac{C_1}{2}\int_s^T\int_M
\widetilde Y^2f^{m-1}\varphi^{m+1}\,d\mu\,dt\notag\\
\leq&-\int_s^T\int_M\rho\langle A\nabla f,\nabla(f^{m-1}\varphi^{m+1})\rangle\,d\mu\,dt
-\int_s^T\int_Mf^{m-1}\varphi^{m+1}\partial_tf\,d\mu\,dt\notag\\
&-2(p-1)\int_s^T\int_M\rho f^{m-1}\varphi^{m+1}\langle\nabla v,\nabla f\rangle\,d\mu\,dt.
\end{align}
The use of this test function is justified by first testing with \((f-\varepsilon)_+^{m-1}\varphi^{m+1}\), together with a standard time cut-off, and then passing to the time endpoints and letting \(\varepsilon\to0^+\) by dominated convergence.

For the first term on the right-hand side of \eqref{1-Int-35}, integration by parts gives
\begin{align}\label{1-Int-36}
&\int_s^T\int_M\rho\left\langle A\nabla f,\nabla(f^{m-1}\varphi^{m+1})\right\rangle\,d\mu\,dt\notag\\
=&(m-1)\int_s^T\int_M\rho f^{m-2}\varphi^{m+1}\langle A\nabla f,\nabla f\rangle\,d\mu\,dt\notag\\
&+(m+1)\int_s^T\int_M\rho f^{m-1}\varphi^m\langle A\nabla f,\nabla\varphi\rangle\,d\mu\,dt.
\end{align}
Since
\[|\xi|^2\leq\langle A\xi,\xi\rangle\leq(p-1)|\xi|^2,\qquad \xi\in T_xM,\]
by the Cauchy-Schwarz and Young inequalities, we have
\begin{align}\label{1-Int-37}
&-(m+1)\int_s^T\int_M
\rho f^{m-1}\varphi^m
\langle A\nabla f,\nabla\varphi\rangle\,d\mu\,dt\notag\\
\leq&(m+1)(p-1)\int_s^T\int_M\rho f^{m-1}\varphi^m
|\nabla f||\nabla\varphi|\,d\mu\,dt\notag\\
\leq&\frac{m-1}{2}\int_s^T\int_M\rho f^{m-2}\varphi^{m+1}|\nabla f|^2\,d\mu\,dt\notag\\
&+\frac{(m+1)^2(p-1)^2}{2(m-1)}\int_s^T\int_M\rho f^m\varphi^{m-1}|\nabla\varphi|^2\,d\mu\,dt.
\end{align}
Combining \eqref{1-Int-36} and \eqref{1-Int-37}, we obtain
\begin{align}\label{1-Int-38}
&-\int_s^T\int_M\rho\left\langle A\nabla f,\nabla(f^{m-1}\varphi^{m+1})\right\rangle\,d\mu\,dt\notag\\
\leq&-\frac{m-1}{2}\int_s^T\int_M\rho f^{m-2}\varphi^{m+1}|\nabla f|^2\,d\mu\,dt+Cm\int_s^T\int_M\rho f^m\varphi^{m-1}|\nabla\varphi|^2\,d\mu\,dt,
\end{align}
where \(C=C(p)>0\) is independent of \(m\).

For the second term on the right-hand side of \eqref{1-Int-35}, since \(\varphi(\cdot,s)=0\), integration by parts in time yields
\begin{align}\label{1-Int-39}
-\int_s^T\int_M
f^{m-1}\varphi^{m+1}\partial_tf\,d\mu\,dt=&-\frac1m\int_s^T\int_M\varphi^{m+1}\partial_t(f^m)\,d\mu\,dt\notag\\
=&-\frac1m\int_Mf^m(x,T)\varphi^{m+1}(x,T)\,d\mu\notag\\
&+\frac1m\int_Mf^m(x,s)\varphi^{m+1}(x,s)\,d\mu\notag\\
&+\frac{m+1}{m}\int_s^T\int_Mf^m\varphi^m\partial_t\varphi\,d\mu\,dt\notag\\
\leq&\frac{m+1}{m}\int_s^T\int_Mf^m\varphi^m|\partial_t\varphi|\,d\mu\,dt.
\end{align}
For the last term on the right-hand side of \eqref{1-Int-35}, by Young's inequality,
\begin{align}\label{1-Int-40}
&-2(p-1)\int_s^T\int_M\rho f^{m-1}\varphi^{m+1}\langle\nabla v,\nabla f\rangle\,d\mu\,dt\notag\\
\leq&2(p-1)\int_s^T\int_M\rho f^{m-1}\varphi^{m+1}|\nabla v||\nabla f|\,d\mu\,dt\notag\\
\leq&\frac{m-1}{4}\int_s^T\int_M\rho f^{m-2}\varphi^{m+1}|\nabla f|^2\,d\mu\,dt+\frac{4(p-1)^2}{m-1}
\int_s^T\int_M\rho|\nabla v|^2f^m\varphi^{m+1}\,d\mu\,dt.
\end{align}
Noting that
\[\rho|\nabla v|^2=|\nabla u|^{p-2}\frac{|\nabla u|^2}{u^2}=\frac{|\nabla u|^p}{u^2}=\widetilde Y,\]
we have
\begin{align}\label{1-Int-41}
&\frac{4(p-1)^2}{m-1}\int_s^T\int_M\rho|\nabla v|^2f^m\varphi^{m+1}\,d\mu\,dt\notag\\
=&\frac{4(p-1)^2}{m-1}\int_s^T\int_M\widetilde Yf^m\varphi^{m+1}\,d\mu\,dt\notag\\
\leq&\frac{2(p-1)^2}{m-1}\int_s^T\int_M\widetilde Y^2f^{m-1}\varphi^{m+1}\,d\mu\,dt
+\frac{2(p-1)^2}{m-1}\int_s^T\int_Mf^{m+1}\varphi^{m+1}\,d\mu\,dt.
\end{align}
It follows from \eqref{1-Int-40} and \eqref{1-Int-41} that
\begin{align}\label{1-Int-42}
&-2(p-1)\int_s^T\int_M\rho f^{m-1}\varphi^{m+1}
\langle\nabla v,\nabla f\rangle\,d\mu\,dt\notag\\
\leq&\frac{m-1}{4}\int_s^T\int_M\rho f^{m-2}\varphi^{m+1}|\nabla f|^2\,d\mu\,dt
+\frac Cm\int_s^T\int_M\widetilde Y^2f^{m-1}\varphi^{m+1}\,d\mu\,dt\notag\\
&+\frac Cm\int_s^T\int_Mf^{m+1}\varphi^{m+1}\,d\mu\,dt.
\end{align}
Substituting \eqref{1-Int-38}, \eqref{1-Int-39} and \eqref{1-Int-42} into \eqref{1-Int-35}, we obtain
\begin{align}\label{1-Int-43}
&(p-2)\int_s^T\int_M
f^{m+1}\varphi^{m+1}\,d\mu\,dt+\frac{C_1}{2}\int_s^T\int_M
\widetilde Y^2f^{m-1}\varphi^{m+1}\,d\mu\,dt\notag\\
\leq&-\frac{m-1}{4}\int_s^T\int_M
\rho f^{m-2}\varphi^{m+1}|\nabla f|^2\,d\mu\,dt+Cm\int_s^T\int_M
\rho f^m\varphi^{m-1}|\nabla\varphi|^2\,d\mu\,dt\notag\\
&+\frac{m+1}{m}\int_s^T\int_Mf^m\varphi^m|\partial_t\varphi|\,d\mu\,dt
+\frac Cm\int_s^T\int_M\widetilde Y^2f^{m-1}\varphi^{m+1}\,d\mu\,dt\notag\\
&+\frac Cm\int_s^T\int_Mf^{m+1}\varphi^{m+1}\,d\mu\,dt.
\end{align}
Rearranging the terms gives
\begin{align}\label{1-Int-44}
&\left(p-2-\frac Cm\right)\int_s^T\int_Mf^{m+1}\varphi^{m+1}\,d\mu\,dt
+\left(\frac{C_1}{2}-\frac Cm\right)\int_s^T\int_M
\widetilde Y^2f^{m-1}\varphi^{m+1}\,d\mu\,dt\notag\\
&+\frac{m-1}{4}\int_s^T\int_M\rho f^{m-2}\varphi^{m+1}|\nabla f|^2\,d\mu\,dt\notag\\
\leq&Cm\int_s^T\int_M\rho f^m\varphi^{m-1}|\nabla\varphi|^2\,d\mu\,dt
+\frac{m+1}{m}\int_s^T\int_Mf^m\varphi^m|\partial_t\varphi|\,d\mu\,dt.
\end{align}
Dropping the third term on the left-hand side of \eqref{1-Int-44} yields \eqref{1-Int-34}.
\endproof
Fix \(0<s<T\). Let \(\psi\in C_0^\infty(B(o,2R))\) be a nonnegative cut-off function satisfying
\[0\leq\psi\leq1,\qquad
\psi\equiv1\quad\text{on }B(o,R),\qquad
|\nabla\psi|\leq\frac{C}{R}.\]
Set
\[\varphi(x,t)=(t-s)\psi^2(x).\]
Then
\[\varphi(x,s)=0,\qquad
0\leq\partial_t\varphi=\psi^2\leq1,\]
and
\[|\nabla\varphi|^2=4(t-s)\varphi|\nabla\psi|^2
\leq\frac{CT}{R^2}\varphi.\]
Since \(0\leq\rho=|\nabla u|^{p-2}\leq\Lambda_{\max}\), we have
\begin{align}\label{1-Int-45}
Cm\int_s^T\int_M\rho f^m\varphi^{m-1}|\nabla\varphi|^2
\,d\mu\,dt\leq\frac{CmT\Lambda_{\max}}{R^2}
\int_s^T\int_M f^m\varphi^m\,d\mu\,dt.
\end{align}
Taking \(m\) sufficiently large in \eqref{1-Int-34} such that
\[p-2-\frac{C}{m}>0,\qquad\frac{C_1}{2}-\frac{C}{m}>0,\]
we obtain
\begin{align}\label{1-Int-46}
\left(p-2-\frac{C}{m}\right)
\int_s^T\int_M(f\varphi)^{m+1}\,d\mu\,dt\leq
\left(\frac{m+1}{m}+\frac{CmT\Lambda_{\max}}{R^2}\right)
\int_s^T\int_M(f\varphi)^m\,d\mu\,dt,
\end{align}
where \(C>0\) is independent of \(m\) and \(R\).

By H\"older's inequality,
\begin{align}\label{1-Int-47}
\int_s^T\int_M(f\varphi)^m\,d\mu\,dt
\leq&\left(\int_s^T\int_M(f\varphi)^{m+1}\,d\mu\,dt\right)^{\frac{m}{m+1}}
\left(\int_s^T\int_{B(o,2R)}1\,d\mu\,dt
\right)^{\frac1{m+1}}\notag\\
=&\left(\int_s^T\int_M(f\varphi)^{m+1}\,d\mu\,dt\right)^{\frac{m}{m+1}}
\big[(T-s)\operatorname{vol}(B(o,2R))\big]^{\frac1{m+1}}.
\end{align}

Combining \eqref{1-Int-46} and \eqref{1-Int-47}, we obtain
\begin{align}\label{1-Int-48}
\left(\int_s^T\int_M(f\varphi)^{m+1}\,d\mu\,dt\right)^{\frac1{m+1}}
\leq\frac{\displaystyle\frac{m+1}{m}+\frac{CmT\Lambda_{\max}}{R^2}}
{\displaystyle p-2-\frac{C}{m}}
\big[(T-s)\operatorname{vol}(B(o,2R))\big]^{\frac1{m+1}}.
\end{align}
The inequality is trivial if the integral on the left-hand side vanishes. Since \(\operatorname{Ric}\geq-(n-1)\kappa g\), the Bishop-Gromov volume comparison theorem \cite{Lee2018} yields
\[\operatorname{vol}(B(o,2R))\leq\omega_n(2R)^n\exp\left(2(n-1)\sqrt{\kappa}R\right),\]
where \(\omega_n\) denotes the volume of the unit ball in \(\mathbb R^n\). Hence,
\begin{align}\label{1-Int-49}
\big[(T-s)\operatorname{vol}(B(o,2R))\big]^{\frac1{m+1}}
\leq\big[(T-s)\omega_n\big]^{\frac1{m+1}}(2R)^{\frac{n}{m+1}}
\exp\left(\frac{2(n-1)\sqrt{\kappa}R}{m+1}\right).
\end{align}
In view of \eqref{1-Int-48} and \eqref{1-Int-49}, we choose \(R=m^{\frac{3}{4}}\) such that
\[\frac{m}{R^2}=m^{-\frac{1}{2}}\longrightarrow0,\qquad\frac{R}{m}=m^{-\frac{1}{4}}\longrightarrow0\]
as \(m\to\infty\). Moreover,
\[(2R)^{\frac{n}{m+1}}\longrightarrow1.\]
For any fixed \(R_0>0\), we have \(R>R_0\) for all sufficiently large \(m\). Since \(\psi\equiv1\) on \(B(o,R_0)\), it follows from \eqref{1-Int-48} and \eqref{1-Int-49} that
\begin{align}\label{1-Int-50}
&\left(\int_s^T\int_{B(o,R_0)}
[(t-s)f]^{m+1}\,d\mu\,dt\right)^{\frac1{m+1}}\notag\\
&\leq
\left(\int_s^T\int_M
(f\varphi)^{m+1}\,d\mu\,dt\right)^{\frac1{m+1}}\notag\\
&\leq
\frac{\displaystyle\frac{m+1}{m}
+\frac{CmT\Lambda_{\max}}{R^2}}
{\displaystyle p-2-\frac{C}{m}}
\big[(T-s)\omega_n\big]^{\frac1{m+1}}
(2R)^{\frac{n}{m+1}}\notag\\
&\qquad\times
\exp\left(\frac{2(n-1)\sqrt{\kappa}R}{m+1}\right).
\end{align}
Since \(B(o,R_0)\times(s,T)\) has finite measure, letting \(m\to\infty\) in \eqref{1-Int-50} and using the continuity of \(f\), we obtain
\[\sup_{B(o,R_0)\times(s,T)}(t-s)f(x,t)\leq\frac1{p-2}.\]

For any fixed \((x,t)\in M\times(0,T]\), letting \(s\to0^+\), we obtain
\begin{align}\label{1-Int-51}
f(x,t)\leq\frac1{(p-2)t}.
\end{align}
By the definition of \(f=(\widetilde G-D)_+\), we have
\begin{align}\label{1-Int-52}
\widetilde G\leq&f+D\notag\\
\leq&\frac1{(p-2)t}
+\sqrt{\frac{p^2b^2(n-1)^2\kappa^2\Lambda_{\max}^2}
{2(p-2)C_1}+\frac{(1-\delta)^2K^2}{4(p-2)C_2}}.
\end{align}
Recalling that
\[b=\lambda(p-1),\qquad C_1=(p-2)b(1-b),\]
and using \(\sqrt{x+y}\leq\sqrt{x}+\sqrt{y}\) for \(x,y\geq0\), we conclude that
\begin{align}\label{1-Int-53}
&\lambda(p-1)\frac{|\nabla u|^p}{u^2}
+\delta a(t)u^{\sigma-1}-\frac{u_t}{u}\notag\\
&\leq\frac1{(p-2)t}
+\frac{p(n-1)}{p-2}
\sqrt{\frac{b}{2(1-b)}}\,\kappa\Lambda_{\max}
+\frac{1-\delta}{2\sqrt{(p-2)C_2}}K\notag\\
&=\frac1{(p-2)t}
+C_5\kappa\Lambda_{\max}+C_6K,
\end{align}
where
\[C_5=\frac{p(n-1)}{p-2}
\sqrt{\frac{b}{2(1-b)}},\qquad
C_6=\frac{1-\delta}{2\sqrt{(p-2)C_2}}\]
are positive constants depending only on \(n,p,\sigma,\lambda\) and \(\delta\). Taking the supremum over \(M\) for each fixed \(t\in(0,T]\), this completes the proof of Theorem \ref{thm-1}.
\section{Proof of Theorem 1.2}
We retain the notation used in the proof of Theorem \ref{thm-1}. In the absence of an upper bound on \(|\nabla u|^{p-2}\), we estimate both the curvature term and the spatial cut-off term using the assumption \(0<u\leq M_0\). Recall that
\[b=\lambda(p-1),\qquad \rho=|\nabla u|^{p-2},\]
and
\[\widetilde Y=\frac{|\nabla u|^p}{u^2},\qquad\widetilde Z=a(t)u^{\sigma-1}.\]
Since \(0<u\leq M_0\), we have
\begin{align}\label{2-Int-1}
\rho&=u^{\frac{2(p-2)}p}\widetilde Y^{1-\frac2p}\leq M_0^{\frac{2(p-2)}p}
\widetilde Y^{1-\frac2p}.
\end{align}
By Young's inequality,
\begin{align}\label{2-Int-2}
pb(n-1)\kappa\rho\widetilde Y
\leq&pb(n-1)\kappa M_0^{\frac{2(p-2)}p}
\widetilde Y^{2-\frac2p}\notag\\
\leq&\frac{C_1}{2}\widetilde Y^2+C_7\kappa^pM_0^{2(p-2)},
\end{align}
where
\[C_7=\frac1p\left[\frac{2(p-1)}{pC_1}\right]^{p-1}[pb(n-1)]^p.\]
As in \eqref{1-Int-30}, we have
\begin{align}\label{2-Int-3}
(1-\delta)a_tu^{\sigma-1}
\geq-C_2\widetilde Z^2
-\frac{(1-\delta)^2}{4C_2}K^2.
\end{align}
Set
\[D=\sqrt{\frac{C_7\kappa^pM_0^{2(p-2)}}{p-2}
+\frac{(1-\delta)^2K^2}{4(p-2)C_2}}\]
and
\[f=(\widetilde G-D)_+.\]
Combining Lemma \ref{lem1-Int-1} with \eqref{2-Int-2}, \eqref{2-Int-3} and the evolution inequality for \(\widetilde G\), we obtain
\begin{align}\label{2-Int-4}
(\mathcal L_u-\partial_t)f
\geq&(p-2)f^2+\frac{C_1}{2}\widetilde Y^2+2(p-1)\rho\langle\nabla v,\nabla f\rangle
\end{align}
on \(\{f>0\}\).

Fix \(0<s<T\). Let \(\psi\) be the cut-off function used in the proof of Theorem \ref{thm-1}. Set
\[\varphi(x,t)=(t-s)\psi^p(x).\]
Then
\[0\leq\partial_t\varphi=\psi^p\leq1\]
and
\begin{align}\label{2-Int-5}
|\nabla\varphi|^2=&p^2(t-s)^{\frac2p}
\varphi^{2-\frac2p}|\nabla\psi|^2\notag\\
&\leq\frac{CT^{\frac2p}}{R^2}\varphi^{2-\frac2p}.
\end{align}
Since \(0<1-\frac2p<1\), we have \(x^{1-\frac2p}\leq1+x\) for all \(x\geq0\). Thus, by Young's inequality,
\begin{align}\label{2-Int-6}
(f\varphi)^m(\widetilde Y\varphi)^{1-\frac2p}\leq&(f\varphi)^m(1+\widetilde Y\varphi)\notag\\
\leq&(f\varphi)^m+\frac12(f\varphi)^{m+1}+\frac12\widetilde Y^2f^{m-1}\varphi^{m+1}.
\end{align}
It follows from \eqref{2-Int-1}, \eqref{2-Int-5} and \eqref{2-Int-6} that
\begin{align}\label{2-Int-7}
Cm\int_s^T\int_M\rho f^m\varphi^{m-1}|\nabla\varphi|^2\,d\mu\,dt\leq&\frac{CmT^{\frac2p}M_0^{\frac{2(p-2)}p}}{R^2}\int_s^T\int_M
(f\varphi)^m(\widetilde Y\varphi)^{1-\frac2p}
\,d\mu\,dt\notag\\
\leq&\frac{CmT^{\frac2p}M_0^{\frac{2(p-2)}p}}{R^2}
\left\{\int_s^T\int_M(f\varphi)^m\,d\mu\,dt
\right.\notag\\
&\qquad+\int_s^T\int_M(f\varphi)^{m+1}\,d\mu\,dt\notag\\
&\qquad\left.+\int_s^T\int_M\widetilde Y^2f^{m-1}\varphi^{m+1}\,d\mu\,dt
\right\}.
\end{align}
Taking \(R=m^{\frac{3}{4}}\) and setting
\[\varepsilon_m=\frac{CT^{\frac2p}M_0^{\frac{2(p-2)}p}}{\sqrt m},\]
we have \(\varepsilon_m\to0\) as \(m\to\infty\).
Applying Lemma \ref{lem1-Int-3} to \eqref{2-Int-4} and using \eqref{2-Int-7} together with \(0\leq\partial_t\varphi\leq1\), we obtain
\begin{align}\label{2-Int-8}
&\left(p-2-\frac Cm-\varepsilon_m\right)
\int_s^T\int_M(f\varphi)^{m+1}\,d\mu\,dt
+\left(\frac{C_1}{2}-\frac Cm-\varepsilon_m\right)
\int_s^T\int_M\widetilde Y^2f^{m-1}\varphi^{m+1}\,d\mu\,dt\notag\\
\leq&\left(\frac{m+1}{m}+\varepsilon_m\right)\int_s^T\int_M(f\varphi)^m\,d\mu\,dt.
\end{align}
For sufficiently large \(m\), we have
\[p-2-\frac Cm-\varepsilon_m>0,\qquad\frac{C_1}{2}-\frac Cm-\varepsilon_m>0.\]
Dropping the second term on the left-hand side of \eqref{2-Int-8} and applying H\"older's inequality, we obtain
\begin{align}\label{2-Int-9}
\left(\int_s^T\int_M
(f\varphi)^{m+1}\,d\mu\,dt\right)^{\frac1{m+1}}
\leq\frac{\displaystyle\frac{m+1}{m}+\varepsilon_m}
{\displaystyle p-2-\frac Cm-\varepsilon_m}
\big[(T-s)\operatorname{vol}(B(o,2R))\big]^{\frac1{m+1}}.
\end{align}
By the same volume comparison argument as in the proof of Theorem \ref{thm-1}, letting \(m\to\infty\) and then \(s\to0^+\), we obtain
\[f(x,t)\leq\frac1{(p-2)t}
\qquad\text{on }M\times(0,T].\]
By the definition of \(f\), we conclude that
\begin{align}\label{2-Int-10}
\lambda(p-1)\frac{|\nabla u|^p}{u^2}+\delta a(t)u^{\sigma-1}-\frac{u_t}{u}
\leq&\frac1{(p-2)t}
+\sqrt{\frac{C_7\kappa^pM_0^{2(p-2)}}{p-2}
+\frac{(1-\delta)^2K^2}{4(p-2)C_2}
}\notag\\
\leq&\frac1{(p-2)t}
+C_8\kappa^{\frac p2}M_0^{p-2}+C_9K,
\end{align}
where
\[C_8=\sqrt{\frac{C_7}{p-2}},\qquad C_9=\frac{1-\delta}{2\sqrt{(p-2)C_2}}.\]
Taking the supremum over \(M\) for each fixed \(t\in(0,T]\) completes the proof of Theorem \ref{thm-2}.
\section{Proofs of the Corollaries}
Proof of Corollary \ref{corr-2}. For convenience, set
\[r=p-2,\qquad q=p-1,\qquad g_0=\frac pn,\qquad \sigma_+=\max\{\sigma,0\}.\]
Let \(b=\lambda(p-1)\in(0,1)\) and choose
\[\delta=
\begin{cases}
-b\beta,&\text{in case (1)},\\
b\beta,&\text{in case (2)}.
\end{cases}\]
In both cases, we have $\delta<1$, $\delta a(t)=b\beta|a(t)|$.
Let
\[h=bg_0,\qquad V=X+(1-b)Y,\qquad c=1-\delta,\]
and
\[Q_b=r+b(Q-r).\]
We claim that, for \(X>0\), \(Y\geq0\) and \(Z\) satisfying the corresponding sign condition,
\[H(X,Y,Z)\geq Q_bX^2+C_1Y^2,\]
where
\[C_1=rb(1-b)>0.\]
(1) For \(Z\leq0\) and \(\sigma>q\), taking
\[\delta=-b\beta,\qquad\beta=\frac{\sigma-q}{r(1+\sigma)},\]
we have
\[q-\sigma-r\delta(1+\sigma)=-(1-b)(\sigma-q)<0\]
and
\[(1-\sigma)[qb-\delta(q\sigma+br)]<0.\]
Since \(XZ,YZ\leq0\), it follows from \eqref{1-Int-22} that
$$H(X,Y,Z)\geq rX^2+C_1Y^2+h(V+cZ)^2+r\sigma b\beta cZ^2.$$
Set $E=r\sigma b\beta c>0$.
Completing the square, we obtain
\begin{align}
h(V+cZ)^2+EZ^2=&(hc^2+E)\left(Z+\frac{hcV}{hc^2+E}\right)^2+\frac{hE}{hc^2+E}V^2\notag\\
\geq&\frac{bg_0r\sigma\beta}{g_0(1+b\beta)+r\sigma\beta}V^2\notag\\
\geq&\frac{bg_0r\sigma\beta}{g_0(1+\beta)+r\sigma\beta}X^2\notag\\
=&b(Q-r)X^2\notag.
\end{align}
where we have used \(V\geq X>0\) and \(0<b<1\). Thus,
$$
H(X,Y,Z)\geq[r+b(Q-r)]X^2+C_1Y^2=Q_bX^2+C_1Y^2.
$$
(2) For \(Z\geq0\) and \(\sigma\leq1\), taking
\[\delta=b\beta,\qquad\beta=\frac{g_0}{g_0+r\sigma_+},\]
we have $0<\delta<1$ and $g_0(1-\beta)=r\sigma_+\beta$.
Hence,
$$hc-r\sigma_+\delta=bg_0(1-b\beta)-br\sigma_+\beta=bg_0\beta(1-b)>0.$$
Expanding the terms involving \(Z\) in \eqref{1-Int-22}, we obtain
$$
H(X,Y,Z)=hV^2+rX^2+C_1Y^2+D_bXZ+E_bYZ+F_bZ^2,
$$
where
$$D_b=2hc+q-\sigma-r\delta(1+\sigma),$$
$$E_b=2h(1-b)c+(1-\sigma)[qb-\delta(q\sigma+br)],$$
and $F_b=c(hc-r\sigma\delta)$. Since \(\sigma\leq\sigma_+\leq1\), we have
\[F_b\geq c(hc-r\sigma_+\delta)>0\]
and
$$D_b\geq2hc+q-\sigma_+-r\delta(1+\sigma_+)=2(hc-r\sigma_+\delta)+(1-\sigma_+)
+r[1-\delta(1-\sigma_+)]>0.$$
Noting that \(q\geq g_0\), we have
\begin{align}
qb-\delta(q\sigma+br)\geq qb-b\beta(q\sigma_++br)=&b\beta\left[q(1-\sigma_+)+\frac{qr\sigma_+}{g_0}-br\right]\notag\\
\geq&b\beta[q(1-\sigma_+)+r\sigma_+-br]\notag\\
=&b\beta[(1-\sigma_+)+r(1-b)]>0.\notag
\end{align}
It follows that \(E_b\geq0\). Since \(X,Y,Z\geq0\) and \(V\geq X\), we obtain
$$H(X,Y,Z)\geq hV^2+rX^2+C_1Y^2\geq(r+h)X^2+C_1Y^2=Q_bX^2+C_1Y^2.$$
If \(a\equiv0\), then \(Z=0\). Taking \(\delta=0\) in \eqref{1-Int-22}, we obtain
\[H(X,Y,0)\geq(r+h)X^2+C_1Y^2.\]
This proves the claim. Since \(\operatorname{Ric}\geq0\), \(a_t\geq0\) and \(\delta<1\), by \eqref{1-Int-28}, we have
\begin{align}
(\mathcal L_u-\partial_t)\widetilde G
\geq&Q_b\widetilde G^2+C_1\widetilde Y^2+2(p-1)\rho
\langle\nabla v,\nabla\widetilde G\rangle\notag
\end{align}
in the weak sense on \(\{\widetilde G>0\}\).

Set
\[F=\frac{Q_b}{r}(\widetilde G)_+.\]
On \(\{F>0\}\), we have
\begin{align}
(\mathcal L_u-\partial_t)F\geq&
rF^2+\frac{Q_b}{r}C_1\widetilde Y^2+2(p-1)\rho\langle\nabla v,\nabla F\rangle\notag\\
\geq&(p-2)F^2+\frac{C_1}{2}\widetilde Y^2+2(p-1)\rho\langle\nabla v,\nabla F\rangle,
\end{align}
where we have used \(Q_b>r=p-2\).

Thus, \(F\) satisfies \eqref{1-Int-26} in the weak sense on \(\{F>0\}\). Applying Lemma \ref{lem1-Int-3} to \(F\) and arguing as in \eqref{1-Int-45}-\eqref{1-Int-51} under the assumption \(|\nabla u|^{p-2}\leq\Lambda_{\max}\), or as in \eqref{2-Int-5}-\eqref{2-Int-9} under the assumption \(0<u\leq M_0\), we obtain
\[
F(x,t)\leq\frac1{(p-2)t}.
\]
By the definition of \(F\), we have
\[b\left(\frac{|\nabla u|^p}{u^2}+\beta|a(t)|u^{\sigma-1}\right)-\frac{u_t}{u}
\leq\frac1{Q_bt}.\]
Since \(Q_b\to Q\) as \(b\to1^-\), letting \(b\to1^-\) yields \eqref{0-Int-4}.

In particular, if \(a\equiv0\), taking \(Q_b=r+h\) and letting \(b\to1^-\), we obtain
\[\frac{|\nabla u|^p}{u^2}-\frac{u_t}{u}\leq\frac{n}{[p+n(p-2)]t}.\]
This completes the proof.

Proof of Corollary \ref{corr-3}. By Corollary \ref{corr-2}, we have
\[\frac{|\nabla u|^p}{u^2}+\beta|a(t)|u^{\sigma-1}-\frac{u_t}{u}\leq\frac1{Qt}.\]
Since \(\beta|a(t)|u^{\sigma-1}\geq0\), it follows that
\begin{align}\label{3-Int-1}
\frac{u_t}{u}\geq\frac{|\nabla u|^p}{u^2}-\frac1{Qt}.
\end{align}
Set
\[\alpha=\frac{p-2}{p-1},\qquad w=u^\alpha.\]
Noting that \(\alpha-2=p(\alpha-1)\), we have
\begin{align}\label{3-Int-2}
|\nabla w|^p=\alpha^pu^{p(\alpha-1)}|\nabla u|^p=\alpha^pu^{\alpha-2}|\nabla u|^p.
\end{align}
Multiplying \eqref{3-Int-1} by \(\alpha u^\alpha\) and using \eqref{3-Int-2}, we obtain
\begin{align}\label{3-Int-3}
w_t=\alpha u^{\alpha-1}u_t\geq&\alpha u^{\alpha-2}|\nabla u|^p-\frac{\alpha}{Qt}u^\alpha\notag\\
=&\alpha^{1-p}|\nabla w|^p-\frac{\theta}{t}w,
\end{align}
where
\[\theta=\frac{\alpha}{Q}=\frac{p-2}{(p-1)Q}.\]
Let
\[W(x,t)=t^\theta w(x,t)=t^\theta u^\alpha(x,t).\]
It follows from \eqref{3-Int-3} that
\begin{align}\label{3-Int-4}
W_t=t^\theta\left(w_t+\frac{\theta}{t}w\right)\geq&\alpha^{1-p}t^\theta|\nabla w|^p\notag\\
=&\alpha^{1-p}t^{-(p-1)\theta}|\nabla W|^p\notag\\
=&\alpha^{1-p}t^{-\frac{p-2}{Q}}|\nabla W|^p.
\end{align}
Since \(Q>p-2\), introducing the change of variables
\[\tau=\frac{t^{1-\frac{p-2}{Q}}}{1-\frac{p-2}{Q}},\qquad\mathcal W(x,\tau)=W(x,t(\tau)),\]
we obtain
\begin{align}\label{3-Int-5}
\partial_\tau\mathcal W=t^{\frac{p-2}{Q}}W_t\geq\alpha^{1-p}|\nabla\mathcal W|^p.
\end{align}
For any \(x_1,x_2\in M\) and \(0<t_1<t_2\leq T\), set
\[\tau_i=\frac{t_i^{1-\frac{p-2}{Q}}}{1-\frac{p-2}{Q}},\qquad i=1,2.\]
By the Hopf-Rinow theorem, there exists a constant-speed minimizing geodesic
\[\gamma:[\tau_1,\tau_2]\longrightarrow M\]
joining \(x_1\) to \(x_2\) such that
\[\gamma(\tau_1)=x_1,\qquad\gamma(\tau_2)=x_2,\]
and
\[|\dot\gamma(\tau)|=\frac{d(x_1,x_2)}{\tau_2-\tau_1}.\]
By \eqref{3-Int-5} and Young's inequality, we have
\begin{align}\label{3-Int-6}
\frac{d}{d\tau}\mathcal W(\gamma(\tau),\tau)=\partial_\tau\mathcal W+\langle\nabla\mathcal W,\dot\gamma\rangle
\geq&\alpha^{1-p}|\nabla\mathcal W|^p-|\nabla\mathcal W||\dot\gamma|\notag\\
\geq&-\frac{\alpha(p-1)}{p^{\frac p{p-1}}}
|\dot\gamma|^{\frac p{p-1}}\notag\\
=&-\frac{p-2}{p^{\frac p{p-1}}}\left(\frac{d(x_1,x_2)}{\tau_2-\tau_1}\right)^{\frac p{p-1}},
\end{align}
where we have used
\[xy\leq\alpha^{1-p}x^p+\frac{\alpha(p-1)}{p^{\frac p{p-1}}}y^{\frac p{p-1}},\qquad x,y\geq0.\]
Integrating \eqref{3-Int-6} over \([\tau_1,\tau_2]\), we obtain
\begin{align}\label{3-Int-7}
\mathcal W(x_1,\tau_1)-\mathcal W(x_2,\tau_2)\leq&\frac{p-2}{p^{\frac p{p-1}}}
\int_{\tau_1}^{\tau_2}|\dot\gamma(\tau)|^{\frac p{p-1}}\,d\tau
=\frac{p-2}{p^{\frac p{p-1}}}\frac{d^{\frac p{p-1}}(x_1,x_2)}{(\tau_2-\tau_1)^{\frac1{p-1}}}.
\end{align}
Recalling that
\[\mathcal W(x_i,\tau_i)=t_i^\theta u^\alpha(x_i,t_i),\qquad i=1,2,\]
and
\begin{align}
\tau_2-\tau_1=&\frac{t_2^{1-\frac{p-2}{Q}}-t_1^{1-\frac{p-2}{Q}}}{1-\frac{p-2}{Q}}
=I_Q(t_1,t_2),\notag
\end{align}
we conclude that
\begin{align}
t_1^\theta u^\alpha(x_1,t_1)\leq t_2^\theta u^\alpha(x_2,t_2)+\frac{p-2}{p^{\frac p{p-1}}}
\left[\frac{d^p(x_1,x_2)}{I_Q(t_1,t_2)}\right]^{\frac1{p-1}}.\notag
\end{align}
This completes the proof.

Proof of Corollary \ref{corr-4}. Fix \(x\in M\). Multiplying \eqref{0-Int-4} by \(t^{\frac{1}{Q}}u\) and rearranging, we obtain
\begin{align}\label{3-Int-8}
\frac{d}{dt}\left(t^{\frac1Q}u(x,t)\right)
=t^{\frac1Q}\left(u_t+\frac{u}{Qt}\right)\geq t^{\frac1Q}\left(\frac{|\nabla u|^p}{u}+\beta|a(t)|u^\sigma\right).
\end{align}
Integrating from \(t_1\) to \(t_2\), we obtain
\begin{align}\label{3-Int-9}
t_2^{\frac1Q}u(x,t_2)-t_1^{\frac1Q}u(x,t_1)\geq\int_{t_1}^{t_2}t^{\frac1Q}
\left(\frac{|\nabla u|^p}{u}+\beta|a(t)|u^\sigma\right)(x,t)\,dt,
\end{align}
which proves \eqref{0-Int-7}.

Since the integrand is nonnegative, the function
\[t\mapsto t^{\frac1Q}u(x,t)\]
is nondecreasing on \((0,T]\). Thus,
\[u(x,t_1)\leq\left(\frac{t_2}{t_1}\right)^{\frac1Q}u(x,t_2).\]
This proves \eqref{0-Int-6}.

\bibliographystyle{Plain}

\end{document}